\documentclass[english,11pt]{article}
\usepackage[english]{babel}
\usepackage[normalem]{ulem}

\usepackage{amssymb,amsmath,amsthm,mathtools,braket,aligned-overset}
\usepackage{thmtools,thm-restate}
\usepackage{etoolbox}
\usepackage{graphicx,xcolor}
\usepackage{float}
\usepackage{caption,subcaption}
\usepackage{tikz}
\usetikzlibrary{calc,decorations.pathmorphing,decorations.text,decorations.markings,matrix}

\usepackage{array,booktabs}
\usepackage{enumerate,enumitem}

\usepackage[linesnumbered,ruled,vlined]{algorithm2e}

\usepackage{appendix}
\usepackage{titlesec}
\usepackage{authblk}

\usepackage[hidelinks]{hyperref}
\usepackage[capitalise,nameinlink,noabbrev]{cleveref}
\usepackage{cite}

\theoremstyle{plain}
\newtheorem{thm}{Thm}[section]

\newtheorem{theorem}[thm]{Theorem}
\newtheorem{lemma}[thm]{Lemma}

\newtheorem{proposition}[thm]{Proposition}
\newtheorem{conjecture}[thm]{Conjecture}
\newtheorem{problem}[thm]{Problem}

\AtBeginEnvironment{proof}{\setcounter{case}{0}}

\newenvironment{proof*}{\noindent \emph{Proof of the claim.}}{\hfill$\Diamond$}

\newcommand{\e}{\varepsilon}

\allowdisplaybreaks[4]

\begin{document}

\title{Find more sparse subsets and balanced partitions\\ in $K_3$-free graphs}

\author{Jiaao Li$^1$}
\author{Xinyuan Li$^1$}
\author{Yan Wang$^2$}
\author{Zhouningxin Wang$^1$}

\affil{\small $^1$School of Mathematical Sciences and LPMC, Nankai University, Tianjin 300071, China \linebreak
$^2$School of Mathematical Sciences, Shanghai Jiao Tong University, Shanghai 200240, China \linebreak Emails: lijiaao@nankai.edu.cn; xinyuanli@mail.nankai.edu.cn; yan.w@sjtu.edu.cn; wangzhou@nankai.edu.cn}

\maketitle

\begin{abstract}
Erd\H{o}s proposed the local density problem for triangle-free graphs, which asks for the existence of one sparse subset of prescribed size spanning few edges. He conjectured that for any $17/30\leq \alpha \leq 1$, every $n$-vertex triangle-free graph contains an $\alpha n$-vertex subset spanning at most $\frac{1}{2}(\alpha-\frac{1}{2})n^2$ edges. Balogh, Clemen, and Lidick\'y confimred this conjecture for $\alpha> 0.579$ by using the flag algebra method.

In this paper, we investigate a natural extension of this problem by seeking multiple disjoint sparse subsets. More precisely, we prove that for every integer $k$ with $1\leq k\leq 6$ and every rational number $\alpha$ such that $7/(6k+6)\leq\alpha\leq 1/k$, every triangle-free graph contains $k$ pairwise disjoint $\alpha n$-vertex subsets, each spanning at most $\frac{1}{k+1}(\alpha-\frac{1}{k+1})n^{2}$ edges. 
Note that the case $\alpha = 1/k$ corresponds precisely to the balanced $k$-partition problem in triangle-free graphs, proposed by Balogh, Clemen, and Lidick\'y. 
Moreover, for each $k\geq 2$, and $n$ is a sufficiently large integer divisible by $k(k+1)$, we show that every $n$-vertex triangle-free graph admits a balanced $k$-partition with each part spanning at most $\frac{n^2}{k(k+1)^2}$ edges. As a corollary, we also obtain a $\ell_p$-norm bound for balanced $k$-partition when $p$ is sufficient large depending on $k$. 
All our results in this paper are tight.
\end{abstract}

\section{Introduction}
Given a positive real number $\alpha$ and a graph $G$, a natural question is how sparse an $\alpha n$-vertex subset of $G$ can be.
For a complete graph or an empty graph, the edges are distributed uniformly, and hence every $\alpha n$-vertex subset spans the same number of edges. However, once additional conditions, such as a restriction on clique number, are imposed, this is no longer the case.
Erd\H os \cite{1975-erdos} initiated the study of sparse $\alpha n$-vertex subsets in triangle-free graphs by proposing the following Sparse Half Conjecture, which he regarded as one of his favorite conjectures \cite{1975-erdos,1997-erdos}.
\begin{conjecture}
    Every $n$-vertex triangle-free graph contains $\frac{n}{2}$ vertices spanning at most $\frac{1}{50}n^2$ edges.
\end{conjecture}
While the Sparse Half Conjecture focuses on the case $\alpha=\frac{1}{2}$, Erd\H os \cite{1994-erdos} also proposed the following conjecture for values of $\alpha$ close to $1$, concerning the existence of sparse subsets.
\begin{conjecture}[\cite{1994-erdos}]\label{conj-local density}
    For $\frac{17}{30}\leq \alpha \leq 1$, every $n$-vertex triangle-free graph contains $\alpha n$ vertices spanning at most $\frac{1}{2}(\alpha-\frac{1}{2})n^2$ edges.
\end{conjecture}
For positive integers $a_1,\ldots,a_k$, let $K_k[a_1,\ldots,a_k]$ denote the complete $k$-partite graph whose parts have sizes $a_1,\ldots,a_k$, respectively.
For $\alpha>0.6$, Krivelevich \cite{1995-krivelevich} proved~\cref{conj-local density}, and Liu and Ma \cite{2022-ma} determined the corresponding extremal graph $K_{2}[\frac{n}{2},\frac{n}{2}]$. 
The best result currently known towards \cref{conj-local density} establishes the conjecture for $\alpha>0.579$, compared with the conjectured range $\alpha\geq \frac{17}{30}\approx 0.5667$. This was proved by Balogh, Clemen, and Lidick\'y~\cite{2024-balogh} using the flag algebra method.

\begin{theorem}[\cite{2024-balogh}]\label{thm-0.579}  
    Let $\alpha>0.579$. Then every $n$-vertex triangle-free graph contains $\alpha n$ vertices spanning at most $\frac{1}{2}(\alpha-\frac{1}{2})n^2$ edges.
\end{theorem}


For more results according to sparse halves conjecture and local density problem, the interested readers can refer to \cite{2019-reiher, 1990-chung, 2003-sudakov, 2006-sudakov, 2015-norin, 2021-razborov, 2023-reiher, 2026-bispo, 1998-brandt}
In this paper, we study the problem of finding $k$ disjoint sparse subsets for $k\geq1$.
Our first main theorem is as follows.

\begin{theorem}\label{thm-find more sparse subsets}
    Let $k$ be an integer with $1\leq k\leq 6$ and let $\alpha$ be a rational number with $\frac{7}{6(k+1)}\leq \alpha\leq \frac{1}{k}$. Assume $n$ is sufficiently large satisfying that $k(k+1)|n$ and $\alpha n$ is an integer. Then every $n$-vertex triangle-free graph contains $k$ disjoint $\alpha n$-subsets such that each spans at most $\frac{1}{k+1}(\alpha-\frac{1}{k+1})n^2$ edges.
\end{theorem}

For a graph $G$ and a vertex subset $A\subseteq V(G)$, let $e(A)$ denote the number of edges spanned by $A$, and let $\frac{2e(A)}{|A|^2}$ denote the density of $A$ in $G$. While local density result (Theorem \ref{thm-0.579} with $\alpha=7/12$) enables us to find an $\frac{7}{12}n$-subset of density at most $\frac{12}{49}$, our result (Theorem~\ref{thm-find more sparse subsets} with $\alpha=\frac{7}{6(k+1)}$) enables us to find $k$ disjoint $\frac{7n}{6(k+1)}$-subsets of density at most $\frac{12}{49}$ for $2\leq k\leq 6$. That is, we can find more disjoint subsets of the same sparse density as that found by local density result with $\alpha=\frac{7}{12}\approx 0.58333$ (while they prove it for $\alpha>0.579$).

Note that when $\alpha=\frac{1}{k}$, finding $k$ disjoint sparse $\frac{n}{k}$-subsets is equivalent to finding a balanced $k$-partition with each part sparse in a triangle-free graph, which was considered by Balogh, Clemen, and Lidick\`{y} in \cite{2024-balogh}.
They introduce the $\ell_p$-norm of balanced partition. Given a balanced $k$-partition $V(G)=A_1\cup\dots\cup A_k$, denoted by $(e(A_i)_i)$ the vector containing $e(A_i)$ as entries. That is $(e(A_i)_i)=(e(A_1),\dots,e(A_k))$. Further, for $p\in [1,+\infty]$ and integer $k\geq2$, we define 
\[
D_{k,p}^b(G)=\min_{\text{balanced k-partition}}\|e(A_i)_i\|_p,
\]
where $\|e(A_i)_i\|_p=(\sum_{i=1}^ke^p(A_i))^{1/p}$.
Here $p$ can take value infinity and we obtain the infinity norm of a vector. 
A natural problem is to determine the maximum of $D_{k,p}^b(G)$ over all $n$-vertex triangle-free graphs.
\begin{problem}\label{conj-balanced partition conjecture in K3 free graph}
    For each integer $k\geq2$, and sufficiently large integer $n$ divisible by $k$, determine the maximum of $D_{k,p}^b(G)$ for all $n$-vertex triangle-free graphs.
\end{problem}

In the same paper, Balogh, Clemen, and Lidick\`{y} \cite{2024-balogh} obtained results for infinity norm of balanced $2$-partition and balanced $3$-partition in triangle-free graphs.
As a direct corollary of \cref{thm-find more sparse subsets} with $\alpha=\frac{1}{k}$ and $n$ satisfying $k(k+1)|n$, we can also obtain the bound $\frac{1}{k(k+1)^2}n^2$ for infinity norm of balanced $k$-partition with $2\leq k\leq6$. Write $F_k(G)=D_{k,+\infty}^b(G)$.
Actually, we completely solve \cref{conj-balanced partition conjecture in K3 free graph} with $p=+\infty$ as follows. 
\begin{theorem}\label{thm-balanced partition-all k}
Let integers $k\geq2$, $n=k((k+1)t+i)$ with $t\in \mathbb{N}$ and $0\leq i\leq k$. Assume $n$ is sufficiently large. Then the following results hold. 
\begin{enumerate}[label=(\roman*)]
    \item If $i=0$, that is $k(k+1)|n$, then every $n$-vertex triangle-free graph $G$ satisfies
    \[
    F_k(G)\le \frac{n^2}{k(k+1)^2}.
    \]
    \item If $i\not=0$, then every $n$-vertex triangle-free graph $G$ satisfies 
    \[
    F_k(G)\le \frac{n^2}{k(k+1)^2}+\frac{(k+1-i)(k-1)}{k(k+1)^2}n-(\frac{k+1-i}{k+1})^2.
    \]
    \end{enumerate}
\end{theorem}
For a complete bipartite graph $K_{2}[a,n-a]=A\cup B$ with $k|n$, $|A|=a\leq \lfloor\frac{n}{k+1}\rfloor$ and $|B|=n-a$, the parameter $D_{k,+\infty}^{b}$ equals the minimum of $a(\frac{n}{k}-a)$ and $\lceil\frac{a}{k}\rceil(\frac{n}{k}-\lceil\frac{a}{k}\rceil)$. The former value is taken when assigning the shore $A$ into one part; the later value is take when assigning the shore $A$ into $k$ part in balance. It is not hard to check one of these two assignments is the ``best'' assignment making $D_{k,+\infty}^b$ minimum in $K_{2}[a,n-a]$. 

For the other value $j\lfloor\frac{n}{k+1} \rfloor\leq a< (j+1)\lfloor\frac{n}{k+1}\rfloor$, first assign $j$ disjoint $\lfloor\frac{n}{k+1} \rfloor$-subsets of shore $A$ into $j$ parts, and then assign the remaining $a-j\lfloor\frac{n}{k+1} \rfloor$ vertices of shore $A$ into $k$ parts in balance. Finally, assign the vertices of $B$ into $k$ parts such that each part has size $\frac{n}{k}$. It is not hard to check that this assignment (may not be best but) ensure $D_{k,+\infty}^b\leq \lfloor\frac{n}{k+1}\rfloor(\frac{n}{k}-\lfloor\frac{n}{k+1}\rfloor)$. We call such assignment an \emph{independent-core construction} of bipartite graph.

We then make the following remarks for \cref{thm-balanced partition-all k}:
\begin{itemize}
    \item \cref{thm-balanced partition-all k} is tight. We first consider the case $k(k+1)|n$. For every integer $k\geq 2$ and every $1\leq j\leq k$, the complete bipartite graph $K_2[\frac{j}{k+1}n,\frac{k+1-j}{k+1}n]$ attains the bound $D_{k,+\infty}^{b}=\frac{n^2}{k(k+1)^2}$.
    Then consider the case $i\not=0$. The complete bipartite graph $K_2[kt+i-1,k(kt+i-1)+k+1-i]$ attains the bound $D_{k,+\infty}^{b}=\frac{n^2}{k(k+1)^2}+\frac{(k+1-i)(k-1)}{k(k+1)^2}n-(\frac{k+1-i}{k+1})^2$. 
    \item The extremal graph attaining the bound in \cref{thm-balanced partition-all k} is not necessarily bipartite. When $k=5$ and $k(k+1)|n$, a such example is drawn in Figure \ref{fig:Non-bipartite extremal graph}. For the sake of fluency we discuss this fact in the concluding remarks.
    \item The proof of two cases are similar, and we only prove the case $k(k+1)|n$. Proof of the case $k(k+1)\nmid n$ is also discussed in the concluding remarks.
\end{itemize}

In this paper, a stability result of \cref{thm-balanced partition-all k} is obtained and applied to settle a $\ell_p$-norm problem of balanced $k$-partition. Let $B_{k,p}(n)$ be the maximum of $D_{k,p}^{b}(K_{a,n-a})$ over the integer $0\leq a\leq n$. \cref{conj-balanced partition conjecture in K3 free graph} with $p$ sufficiently large depend on $k$ is solved.
\begin{theorem}\label{thm-lp-norm-for large p}
    For every fixed $k\geq2$ there is a finite $p_{0}(k)>1$ such that, for every fixed real $p\geq p_{0}(k)$ and all sufficiently large multiples $n$ of $k$,
    \[
    \max_{\substack{|V(G)|=n\\    
    G\,\text{triangle-free}}} D_{k,p}^{b}(G)=B_{k,p}(n).
    \]
    Every maximizing graph is a complete bipartite graph whose shore sizes attain the maximum defining $B_{k,p}(n)$.
\end{theorem}

The reminder of paper is organized as follows.
In Section \ref{section-propositions} we present several propositions, which are used to estimate the number of edges when graph has some special structures. In Section \ref{section-find more sparse subset}, we prove Theorem \ref{thm-find more sparse subsets}, finding more disjoint sparse subsets. 

From Section \ref{sec:prelim} to Section \ref{sec:mainproof}, we prove Theorem \ref{thm-balanced partition-all k}, settling the infinity norm bound problem of balanced $k$-partition in $K_3$-free graph. In Section \ref{sec:prelim}, the fractional vertex-weight version of Theorem \ref{thm-balanced partition-all k} is derived. Then we settle the case where a triangle-free graph is close to bipartite graph in Section \ref{sec:bipartite}. In Section \ref{sec:mainproof} we complete the proof of Theorem \ref{thm-balanced partition-all k}.

Then in Section \ref{sec:lp-norm} we prove a stability of the infinity norm and prove the $\ell_p$-norm bound, say Theorem \ref{thm-lp-norm-for large p}.
In the last section we end this paper with some remarks.

\section{Some propositions}\label{section-propositions}
Observe that when an $n$-vertex triangle-free graph contains a large independent set $I$ with $|I|\geq \frac{n}{2}$, the number of edges in graph is bounded from above by $|I|(n-|I|)$. The following proposition is a generalization of this observation. To obtain a similar upper bound, we only need to find a subset with few edges, but not necessarily independent.
\begin{proposition}\label{prop-momotone of find two sparse sets}
    Let $\frac{1}{2}\leq\alpha'<\alpha\leq1$. If $G$ is an $\alpha n$-vertex triangle-free graph with an $\alpha'n$-subset $A\subset V(G)$ satisfying $e(A)\leq \frac{1}{2}(\alpha'-\frac{1}{2})n^2$, then $e(G)\leq \frac{1}{2}(\alpha-\frac{1}{2})n^2$. The equality $e(G)= \frac{1}{2}(\alpha-\frac{1}{2})n^2$ holds if and only if $G$ is isomorphic to $K_2[\frac{1}{2}n,(\alpha-\frac{1}{2})n]$. 
\end{proposition}
\begin{proof}
Let $I$ be an independent set of $G$ with maximum size. Since $G$ is triangle-free, for any vertex $v\in V(G)$, $d(v)\leq |I|$. 

If $|I|<\frac{1}{2}n$, then we have
    \begin{align*}
        e(G)&=e(A)+e(A,A^c)+e(A^c)\\
        &\leq e(A)+\sum_{w\in A^c}d(w)\leq e(A)+|A^c||I|\\
        &<\frac{1}{2}(\alpha'-\frac{1}{2})n^2+\frac{1}{2}(\alpha-\alpha')n^2=\frac{1}{2}(\alpha-\frac{1}{2})n^2.
    \end{align*}

If $|I|\geq \frac{1}{2}n$, then we have $$e(G)=e(I^c)+e(I,I^c)\leq \sum_{w\in I^c}d(w)\leq |I^c||I|\leq \frac{1}{2}(\alpha-\frac{1}{2})n^2,$$
as desired. The equality holds if and only if all the above equalities hold, that is to say, we have $|I|=\frac{1}{2}n$, $e(I^c)=0$ and $G$ is isomorphic to $K_2[\frac{1}{2}n,(\alpha-\frac{1}{2})n]$. 
\end{proof}
This proposition has a clear form, and we record it as follows.
\begin{proposition}
    Let $H$ be a triangle-free graph with a subset $S$. Assume $r\leq |S|< |V(H)|\leq 2r$. If $e(S)\leq r(|S|-r)$, then $e(H)\leq r(|V(H)|-r)$. 
    
    Furthermore, the equality $e(H)=r(|V(H)|-r)$ holds if and only if $H$ is isomorphic to a complete bipartite graph with parts size $r$ and $|V(H)|-r$.
\end{proposition}
For each $\alpha'$ with $\frac{1}{k+1}\leq \alpha'\leq\alpha\leq \frac{1}{k}$ and an $\alpha' n$-set $A$ in an $n$-vertex triangle-free graph $G$, we say the vertex set $A$ is \textit{$(k,\alpha)$-sparse} if $e(A)\leq \frac{1}{k+1}(\alpha-\frac{1}{k+1})n^2$, and \textit{$(k,\alpha)$-strictly sparse} if $e(A)<\frac{1}{k+1}(\alpha-\frac{1}{k+1})n^2$. When $k$ and $\alpha$ is clear from the text, we write sparse (or strictly sparse) for simplicity. 
This proposition allows us to find a sparse subset of smaller size when it requires a larger one. 
In deed, with this proposition in hands, when we need a $(k,\alpha)$-sparse $\alpha n$-subset, we only need to find a $(k,\alpha)$-sparse $\alpha' n$-subset $S$, which is smaller and any $(\alpha-\alpha')n$-subset $T$ disjoint with $S$ satisfies $S\cup T$ is $(k,\alpha)$-sparse. 

Given $k\geq1$ and $\frac{1}{k+1}\leq\alpha\leq\frac{1}{k}$, define an $n$-vertex triangle-free graph $G$ to be \textit{extremal}, if for every $k$ disjoint $\alpha n$-subsets $A_1,\dots,A_k$, $\max\{e(A_1),\dots,e(A_k)\}\geq \frac{n^2}{k(k+1)^2}$.
By \cref{prop-momotone of find two sparse sets}, no extremal graph $G$ contains $k$ pairwise disjoint strictly sparse subsets. This is the main idea applied in our proofs.

The following proposition demonstrates that for an independent set $I$ of size slightly less than $\frac{n}{2}$, if there exists a small subset $A$ such that either $G[A]$ contains a matching of size $\frac{|A|}{2}$, or every vertex of $A$ has few neighbors in $I$, then the union $I \cup A$ is sparse.

\begin{proposition}\label{prop-slightly small independet together with a special subset induce sparse set}
    Let $\alpha>\frac{1}{2}$. Assume $I$ is an independent set in $G$ with $(1-\alpha)n\leq|I|< \frac{n}{2}$. Given a subset $A\subseteq V(G)\setminus I$, we have $e(I\cup A)\leq \frac{1}{2}(|I|+\frac{1}{2}|A|)|A|\leq \frac{1}{2}(|I|+|A|-\frac{1}{2}n)n$ if $2(\frac{n}{2}-|I|)\leq|A|\leq (\frac{n}{2}-|I|)+(\alpha-\frac{1}{2})n$ and one of the following holds:
    \begin{enumerate}[label=(\roman*)]
        \item $G[A]$ contains a matching of size $\frac{|A|}{2}$, or
        \item every vertex of $A$ has at most $\frac{1}{2}|I|$ neighbors in $I$.
    \end{enumerate}
\end{proposition}
\begin{proof}
    The inequality $\frac{1}{2}(|I|+\frac{1}{2}|A|)|A|\leq \frac{1}{2}(|I|+|A|-\frac{1}{2}n)n$ holds since $\frac{1}{2}|A|\leq |I|+|A|-\frac{1}{2}n$. It suffices to prove $e(I\cup A)\leq \frac{1}{2}(|I|+\frac{1}{2}|A|)|A|$.    
    If $G[A]$ contains a matching $M$ of size $\frac{|A|}{2}$, then every vertex of $I$ is adjacent to at most one endpoint of each edge of $M$, and thus
    \[
    e(I\cup A)=e(I,A)+e(A)=\sum\limits_{v\in I} d_A(v)+e(A)\leq |I|\cdot (\frac{1}{2}|A|)+\frac{1}{4}|A|^2=\frac{1}{2}(|I|+\frac{1}{2}|A|)|A|.
    \]
    If every vertex in $A$ has at most $\frac{1}{2}|I|$ neighbors in $I$, then similarly we have \[
    e(I\cup A)=e(I,A)+e(A)=\sum\limits_{v\in A} d_I(v)+e(A)\leq |A|\cdot (\frac{1}{2}|I|)+\frac{1}{4}|A|^2=\frac{1}{2}(|I|+\frac{1}{2}|A|)|A|.
    \]
We complete the proof. 
\end{proof}
The upper bound of $e(I\cup A)$ in \cref{prop-slightly small independet together with a special subset induce sparse set} equals that bound obtained in \cref{prop-momotone of find two sparse sets} with $G$ containing an independent set of size $|I|+\frac{1}{2}|A|$. Some cases in the proof of several main theorems are divided  according to this observation.

\section{Find many disjoint sparse subsets}\label{section-find more sparse subset}
In this section, we first find two disjoint sparse subsets, and then find $k$ disjoint sparse subsets for $3\leq k\leq 6$. The proof relies on local density result, say \cref{thm-0.579}.
\begin{theorem}\label{thm-find two sparse subsets}
    Let $\alpha$ be a rational number with $7/18\leq \alpha\leq 1/2$. Assume $n$ is sufficiently large integer satisfying that $6|n$ and $\alpha n$ is an integer. Then every $n$-vertex triangle-free graph contains two disjoint $\alpha n$ vertices each spanning at most $\frac{1}{3}(\alpha-\frac{1}{3})n^2$ edges. 
\end{theorem}
\begin{proof}
    Let $G$ be a triangle-free graph and $\alpha=\frac{7}{18}$. The proof is similar when $\alpha$ takes other value in $[\frac{7}{18},\frac{1}{2}]$. Assume $\alpha(G)\geq \frac{n}{3}$ and let $I$ be the independent set of size $\frac{n}{3}$. In $I^c$, it follows from $|I^c|=\frac{2}{3}n$ and local density result (\cref{thm-0.579}) that $I^c$ contains $\alpha n$ vertices $A_1$ spanning at most $\frac{1}{3}(\alpha-\frac{1}{3})n^2$ edges. Then by Proposition \ref{prop-momotone of find two sparse sets}, any $(\alpha n-\frac{n}{3})$-subset $A_2$ of $(I\cup A_1)^c$ satisfies $e(I\cup A_2)\leq \frac{1}{3}(\alpha-\frac{1}{3})n^2$. And thus we can find two disjoint sparse subsets $A_1$ and $I\cup A_2$.

    Then we assume instead that $(\frac{2}{3}-\alpha)n< \alpha(G)< \frac{1}{3}n$. Take $I\subseteq V(G)$ with $|I|=\alpha(G)$. Let
    \[
    L=\{w\in I^c| d_{I}(w)>\frac{|I|}{2}\}
    \]
    and $F=I^c\setminus L$. Observe that $L$ is independent since any two vertices in $L$ has a common neighbor in $I$. 
    By Proposition \ref{prop-slightly small independet together with a special subset induce sparse set} and any vertex in $F$ has at most $\frac{1}{2}|I|$ neighbors in $I$, any $2(\frac{n}{3}-|I|)$-subset $T\subseteq F$ satisfies $e(T\cup I)\leq \frac{n}{3}(\frac{n}{3}-|I|)$, that is, $T\cup I$ is sparse. Our goal in the remaining proof is to find a $\alpha n$-subset $S$ in $I^c$ such that $e(S)\leq \frac{1}{3}(\alpha-\frac{1}{3})n^2=\frac{1}{54}n^2$ and $|F \setminus S|\geq 2(\frac{n}{3}-|I|)$, which ensures that $S$ is sparse and we can find desired $T$ such that $T\cup I$ is sparse.
    If $|L|\leq (\frac{2}{3}-\alpha)n-(\frac{n}{3}-|I|)$, then
    \[
    |F|=n-|L|-|I|\geq n-((\frac{2}{3}-\alpha)n-(\frac{n}{3}-|I|))-|I|=\alpha n+2(\frac{n}{3}-|I|).
    \]
    By local density result of $K_3$-free graph and $|I^c|\geq \frac{2}{3}n$, we know that $I^c$ contains a $\alpha n$-subset $S$ spanning at most $\frac{1}{3}(\alpha-\frac{1}{3})n^2$ edges. Clearly $|F\setminus S|\geq2(\frac{n}{3}-|I|)$ and we complete.

    If $(\frac{2}{3}-\alpha)n-(\frac{n}{3}-|I|)\leq |L|\leq \alpha(G)= |I|$. For each $w\in L$, we have $d(w)\leq |I|$, $d_{I}(w)>\frac{|I|}{2}$, and thus $d_{F}(w)<\frac{|I|}{2}$. This gives $e(L,F)<\frac{1}{2}|L|\cdot|I|$. And by Tur\'an's Theorem, $e(F)\leq \frac{1}{4}|F|^2$. Then by choosing a $(\alpha n-|L|)$-subset $S'$ in $F$ uniformly at random, we have
    \begin{align*}
        e(S'\cup L)&=e(S',L)+e(S')\\
        &\leq \frac{\alpha n-|L|}{|F|}e(F,L)+(\frac{\alpha n-|L|}{|F|})^2 e(F)\\
        &\leq \frac{1}{2}\frac{\frac{7}{18}n-|L|}{n-|I|-|L|}|L||I|+\frac{1}{4}(\frac{7}{18}n-|L|)^2\\
        &\leq \frac{1}{54}n^2,
    \end{align*}
    where the last inequality follows by letting $x=|I|/n$, $y=|L|/n$, and 
    \[
    \frac{1}{2}\frac{\frac{7}{18}-y}{1-x-y}xy+\frac{1}{4}(\frac{7}{18}-y)^2\leq \frac{1}{2}\frac{\frac{7}{18}-y}{\frac{17}{18}-2y}(y+\frac{1}{18})y+\frac{1}{4}(\frac{7}{18}-y)^2 \leq  \frac{1}{54}
    \]
    holds when $\frac{5}{18}n\leq |I|\leq \frac{n}{3}$ and $\frac{5}{18}n-(\frac{n}{3}-|I|)\leq |L|\leq \alpha(G)= |I|$. Then $S'\cup L$ is a $\alpha n$-subset spanning at most $\frac{1}{3}(\alpha-\frac{1}{3})n^2$ edges, and $|F\setminus S'|=n-|I|-\alpha n\geq 2(\frac{n}{3}-|I|)$, which completes the proof.

    Finally, we assume that $\alpha(G)\leq (\frac{2}{3}-\alpha)n=\frac{5}{18}n$. Now $e(G)\geq (\frac{6}{49}+o(1))n^2$ and $e(G)\leq \frac{1}{2}|I|n\leq \frac{5}{36}n^2$, the number of edges is close to the lower bound which is obtained by random argument. Deleting $N(v)$ removes exactly $\sum_{u\in N(v)}d(u)$ edges. Double counting and Cauchy--Schwarz give
\[
 \frac1n\sum_v e\bigl(V(G)\setminus N(v)\bigr) = e(G)-\frac1n\sum_u d(u)^2 \le e(G)-\frac{4e(G)^2}{n^2}\le\frac{n^2}{16}.
\]
Choose $v$ so that, with $I=N(v)$ and $J=V(G)\setminus I$, we have $e(J)\le n^2/16$.

Choose $U$ of size $7n/9$ with as many vertices of $J$ as possible. Exactly $h=\max\{0,|I|-2n/9\}$ come from $I$, so \(e(U)\le e(J)+5nh/18\).
Order vertices of $U$ by nonincreasing degree in $G[U]$ and pair consecutive vertices. Split each pair between $P$ and $Q$ in turn, minimizing the new internal edges to earlier pairs. An edge within a pair crosses, and each edge to an earlier pair is internal in just one of the two placements. Thus
\[
 e(P)+e(Q)\le\frac{e(U)}2,\qquad
 2|e(P)-e(Q)|\le\sum_{i=1}^{7n/18}(d_{2i-1}-d_{2i})\le\frac{5n}{18},
\]
where $d_1\ge\cdots\ge d_{7n/9}$ are the degrees in $G[U]$. Crossing edges cancel when we subtract the degree sums of the two sides, and the paired gaps sum to at most $d_1-d_{7n/9}$.

Both sides have size $7n/18$. If both span at most $n^2/54$ edges, we are done. Otherwise, the two estimates give
\begin{equation}\label{ineq:lower bound of h}
    \frac{2n^2}{27}\le4\max\{e(P),e(Q)\}
 \le e(J)+\frac{5n}{18}(h+1).
\end{equation}
Using $e(J)\le n^2/16$ gives $h\ge n/24-1>n/36$. Then $|I|\le5n/18$ and \cref{ineq:lower bound of h} yield
\begin{equation}\label{ineq:bound of I and e(J)}
    \frac{1}{4}n\le |I|\le\frac{5}{18}n,\qquad
 e(J)\ge\frac{2}{27}n^2-\frac{5}{18}(|I|-\frac{2}{9}n+1)\geq -\frac{5}{18}n|I|+\frac{11}{81}n^2-\frac{5}{18}n.
\end{equation}

From $J$, repeatedly delete a vertex of maximum current degree. Let $X$ be the first $\frac{7}{18}n-|I|$ vertices deleted and $C=J\setminus X$, so $|C|=11n/18$.
Continue until $7n/18$ vertices $B$ remain. Then $A=I\cup X$ and $B$ are disjoint and each has size $7n/18$. After deleting current maximum degree vertices one by one in a subgraph, the number of edges in the remaining graph is at most that obtained by random choice. Hence
\[
 e(B)\le e(J)\left(\frac{\frac{7}{18}n}{|J|}\right)^2=e(J) \left(\frac{7n}{18(n-|I|)}\right)^2
 \le\frac{n^2}{16}\left(\frac7{13}\right)^2<\frac{n^2}{54}.
\]
By handshaking lemma and $I$ is independent, we have 
\begin{align*}
 e(A)=\sum_{x\in X}d(x)-e(J)+e(C)&\le \frac{5n}{18}(\frac{7}{18}n-|I|)-\left(1-\frac{121n^2}{(18(n-|I|))^2}\right)e(J)\\
 &\leq \frac{5n}{18}(\frac{7}{18}n-|I|)-\left(1-\frac{121n^2}{(18(n-|I|))^2}\right)\frac{n^2}{16} \\
& <\frac{n^2}{54}.
\end{align*}
Here we used \cref{ineq:bound of I and e(J)}.
\end{proof}

Now we are ready to prove Theorem \ref{thm-find more sparse subsets} by Theorem \ref{thm-find two sparse subsets}.

\begin{proof}[Proof of Theorem \ref{thm-find more sparse subsets}]
    The cases $k=1$ and $k=2$ follow directly from Theorem \ref{thm-0.579} and Theorem \ref{thm-find two sparse subsets}. 
    We prove by induction on $k$. We first prove the inductive process, and then the base case $k=3$.
    Assume the case $k=t\geq3$ is already proved and we consider the case $k=t+1$. Assume $\frac{7}{6(t+2)}\leq \alpha\leq \frac{1}{t+1}$, and $G$ is an $n$-vertex triangle-free graph satisfying that for every $t+1$ disjoint $\alpha n$-subsets $A_1,\dots,A_{t+1}$, there exists $i_0$ such that $e(A_{i_0})\geq \frac{1}{t+2}(\alpha-\frac{1}{t+2})n^2$. By random choice argument, we have for every $(t+1)\alpha n$-subset $A$ of $V(G)$, $e(A)\geq (t+1)^2 \frac{1}{t+2}(\alpha-\frac{1}{t+2})n^2+o(n^2)$, which implies that
    \begin{align*}
        e(G)&\geq \frac{1}{(t+1)^2\alpha^2}(t+1)^2 \frac{1}{t+2}(\alpha-\frac{1}{t+2})n^2+o(n^2)\\
        &=\frac{1}{t+2}\frac{\alpha-\frac{1}{t+2}}{\alpha^2}n^2+o(n^2)\\
        &\geq \frac{1}{t+2}\frac{\frac{7}{6(t+2)}-\frac{1}{t+2}}{(\frac{7}{6(t+2)})^2}n^2+o(n^2)\\
        &=\frac{6}{49}n^2+o(n^2),
    \end{align*}
    where the inequality in the second last line follows from the fact that $\frac{7}{6(t+2)}\leq\alpha\leq\frac{1}{t+1}$.
    Then the maximum degree of $G$ is at least $\frac{2e(G)}{n}\geq \frac{12}{49}n+o(n)\geq \frac{n}{t+2}$ when $t\geq3$. Take an independent set $I$ of size $\frac{n}{t+2}$ in $G$. In $I^c$, by induction with parameter $(k,\alpha,n)=(t,\frac{t+2}{t+1}\alpha,\frac{t+1}{t+2}n)$, we can find $t$ disjoint $(\frac{t+2}{t+1}\alpha) (\frac{t+1}{t+2}n)$-subsets $S_1,\dots,S_t$ such that each spans at most
    \[
    \frac{1}{t+1}(\frac{t+2}{t+1}\alpha-\frac{1}{t+1}) (\frac{t+1}{t+2}n)^2=\frac{1}{t+2}(\alpha-\frac{1}{t+2})n^2
    \]
    edges. Then arbitrarily take a $(\alpha-\frac{1}{t+2})n$-subset $S_{t+1}\subseteq (I\cup S_1\cup\dots\cup S_t)^c$, by Proposition \ref{prop-momotone of find two sparse sets} we have $e(I\cup S_{t+1})\leq \frac{1}{t+2}(\alpha-\frac{1}{t+2})n^2$, which is also a sparse subset. Thus we find $t+1$ disjoint desired subsets and complete the induction for $1\leq k\leq 6$.

    Then we only consider the base case $k=3$ and $\alpha=\frac{7}{24}$. Now the maximum degree of $G$ is at least $\frac{12}{49}n+o(n)>\frac{5}{24}n$ when $n$ is sufficiently large. By the proof above we can assume the maximum degree of $G$ is less than $\frac{n}{4}$. Take an independent set $I$ of size $\frac{5}{24}n$. Still we define 
    \[
    L=\{w\in I^c| d_{I}(w)>\frac{1}{2}|I|\}
    \]
    and $F=I^c\setminus L$.
    If $|F|\geq 2\cdot \frac{7}{24}n+2(\frac{n}{4}-|I|)=\frac{2}{3}n$, then by Theorem \ref{thm-find two sparse subsets} we can find two disjoint $\frac{7}{24}n$-subsets $A_1,A_2$ such that $e(A_1),e(A_2)\leq \frac{1}{96}n^2$. Then $|F\setminus(A_1\cup A_2)|\geq 2(\frac{n}{4}-|I|)$. By the definition of $F$ and ~\cref{prop-slightly small independet together with a special subset induce sparse set} we have any $2(\frac{n}{4}-|I|)$-subset $A_3\subseteq F\setminus (A_1\cup A_2)$ satisfies $e(I\cup A_3)\leq \frac{1}{96}n^2$. Now we find three disjoint $\frac{7}{24}n$-subsets each spanning at most $\frac{n^2}{96}$ edges.

    If $|F|\leq \frac{2}{3}n$, then $|L|= n-|I|-|F|\geq \frac{n}{8}$. For each vertex $w\in L$, $d(w)\leq \frac{n}{4}$, $d_{I}(w)>\frac{1}{2}|I|=\frac{5}{48}n$, and thus $d_{F}(w)<\frac{7}{48}n$, $e(L,F)\leq |L|\cdot \frac{7}{48}n$. Trivially $e(F)\leq \frac{1}{2}\cdot |F|\cdot \frac{n}{4}=\frac{n}{8}(\frac{19}{24}n-|L|)$. By choosing a $(\frac{7}{24}n-|L|)$-subset $S\subseteq F$ uniformly at random we have
    \begin{align*}
        e(S\cup L)&\leq \frac{\frac{7}{24}n-|L|}{\frac{19}{24}n-|L|}e(L,F)+(\frac{\frac{7}{24}n-|L|}{\frac{19}{24}n-|L|})^2 e(F)\\
        &\leq \frac{\frac{7}{24}n-|L|}{\frac{19}{24}n-|L|}|L|\cdot\frac{7}{48}n+(\frac{\frac{7}{24}n-|L|}{\frac{19}{24}n-|L|})^2 \cdot \frac{n}{8}(\frac{19}{24}n-|L|)\\
        &\leq \frac{n^2}{96},
    \end{align*}
    where the last inequality follows by calculating the related polynomial, and we omit it. Now $|I\cup L\cup S|=|I|+|L\cup S|=\frac{n}{2}$ and $|(I\cup L\cup S)^c|=\frac{n}{2}$. By Theorem \ref{thm-0.579} $(I\cup L\cup S)^c$ contains $\frac{7}{24}n$ vertices $A_1$ spanning at most $\frac{n^2}{96}$ edges. Then by \Cref{prop-slightly small independet together with a special subset induce sparse set}, any $\frac{2}{24}n$-subset $A_2\subseteq (I\cup L\cup S\cup A_1)^c\subseteq F$ satisfies $e(I\cup A_2)\leq \frac{n^2}{96}$. Totally, $A_1,S\cup L, I\cup A_2$ are three desired sparse subsets and we complete the proof. 
\end{proof}

    When $\alpha=\frac{1}{k}$, Theorem~\ref{thm-find more sparse subsets} yields \cref{conj-balanced partition conjecture in K3 free graph} with $2\leq k\leq 6$ and $p=+\infty$.

\section{Fractional partitions and linear rounding}\label{sec:prelim}
From Section \ref{sec:prelim} to Section \ref{sec:mainproof}, we prove the part (i) of \cref{thm-balanced partition-all k}. Except \cref{lem:complete} and \cref{thm:bipdel}, all the proofs of the part (ii) of \cref{thm-balanced partition-all k} are similar and we omit it. During these three sections we may therefore assume $k(k+1)|n$. We shall prove a fractional vertex-weighted version of this theorem first, and then make more effort to show \cref{thm-balanced partition-all k}.

For a nonnegative vertex-weight vector $\vec{x}\in[0,1]^{V(G)}$, define
\[
\lVert \vec{x}\rVert_1=\sum_vx_v,\qquad
\alpha(\vec{x})=\max_{S\text{ independent}}\sum_{v\in S}x_v,
\]
and
\[
Q(\vec{x})=\sum_{uv\in E(G)}x_ux_v,\qquad B(\vec{x},\vec{y})=\sum_{uv\in E(G)}(x_u y_v+x_v y_u).
\]
Each unordered edge is counted once. We call $\vec{x}$ an \emph{independent core} if its positive
support is independent. Different cores may have overlapping supports, provided that their
total allocation at each vertex does not exceed that vertex's capacity. The vector
$\mathbf{1}_S$ is the indicator of $S$. We next prove an elementary edge-weight estimates, which is exactly a vertex-weighted version of \cref{prop-momotone of find two sparse sets} with $\alpha'=\frac{1}{2}$.
\begin{lemma}\label{lem:edge}
Let $G$ be triangle-free, and $\vec{z}\in [0,1]^{V(G)}$. Then
$Q(\vec{z})\le \alpha(\vec{z})(\|\vec{z}\|_1-\alpha(\vec{z}))$.
\end{lemma}
The proof is completed by summing up the neighbor weights of vertices outside the maximum independent set of $\vec{z}$.

If $k(k+1)\mid n$ and $G$ contains $k$ disjoint independent sets of size $\frac{n}{k+1}$, distribute the remaining $\frac{n}{k+1}$ vertices arbitrarily into $k$ sets of size $\frac{n}{k(k+1)}$, one to supplement each core. \cref{lem:edge} gives the exact target. Every bipartite graph admits these
cores. Indeed, if its two sides have sizes $a,b$ with $a+b=n$, then $\lfloor
a/(\frac{n}{k+1})\rfloor+\lfloor b/(\frac{n}{k+1})\rfloor\ge k$.
During the proof of \cref{thm-find more sparse subsets}, we always find the independent cores of size $\frac{n}{k+1}$ one by one. But it would become much difficult as $k$ becomes larger. Thus we have to find some special structure, such as finding some special independent cores simultaneously.

In the following subsection, we shall establish a lemma to find $k$ disjoint independent core of the same weight (might be slightly smaller than $\frac{n}{k+1}$), while the remaining graph has independence number at most the same weight as those independent core.
\subsection{Packing independent cores of equal mass}
Let $a_k(G)$ be the largest common mass attainable by $k+1$ independent cores. Thus we require $\vec{u_0},\ldots,\vec{u_k}\ge0$, independent supports, equal masses, and $\sum_j \vec{u_j}\le\mathbf{1}_{V(G)}$ coordinatewise. Since every vertex has capacity one,
\[
0<a_k(G)\le\frac n{k+1}.
\]
Positivity follows by dividing the capacity of one vertex equally among the $k+1$ cores.

\begin{lemma}\label{lem:packing}
Put $a=a_k(G)$. There exist independent cores $\vec{x_1},\ldots,\vec{x_k}$ and a nonnegative vector $\vec{y}$ such that
\[
\sum_{j=1}^k \vec{x_j}+\vec{y}=\mathbf{1}_{V(G)},\qquad
\lVert \vec{x_j}\rVert_1=\alpha(\vec{y})=a.
\]
This statement holds for every finite graph.
\end{lemma}
\begin{proof}
Among all tuples of independent cores $(\vec{u_0},\vec{u_1},\dots,\vec{u_{k}})$ satisfying $\sum_{j=0}^k\vec{u_j}\le\mathbf{1}_{V(G)}$, choose
one whose vector of masses, sorted in nondecreasing order, is lexicographically maximal. The
feasible set is a finite union of closed bounded polytopes. The sorted coordinates are
continuous, so maximizing them successively over compact sets gives such a tuple. Its minimum
mass equals $a_k(G)$, since each core can be scaled down to the mass of the smallest core.

For $0\le\lambda\le1$, simultaneously define
\[
\vec{u_j}(\lambda)=\frac{\|\vec{u_0}\|_{1}+(1-\lambda)(\|\vec{u_j}\|_{1}-\|\vec{u_0}\|_{1})}{\|\vec{u_j}\|_{1}}\vec{u_j}\quad(j\ge1),
\qquad \vec{y}(\lambda)=\mathbf{1}_{V(G)}-\sum_{j=1}^k\vec{u_j}(\lambda).
\]
Since $\vec{y}(\lambda)\ge \vec{u_0}$, we have $\alpha(\vec{y}(\lambda))\ge a$. If this inequality were strict
for some $\lambda<1$, extract an independent core of mass $\alpha(\vec{y}(\lambda))$ from the
remainder and use it in place of $\vec{u_0}$. Every other core whose original mass exceeded $a$
still has mass greater than $a$, and every other core of original mass $a$ retains that mass.
Thus the number of entries equal to the original minimum decreases by one. The sorted mass
vector strictly increases at the last position originally occupied by this minimum, a
contradiction.

It follows that $\alpha(\vec{y}(\lambda))=a$ for every $\lambda<1$. As $\alpha$ is continuous, $\alpha(\vec{y}(1))=a$. Taking the endpoint gives $\vec{x_j}=\vec{u_j}(1)$ and $\vec{y}=\vec{y}(1)$.
\end{proof}
With this lemma in hands, we are ready to prove a fractional vertex-weight version of \cref{thm-balanced partition-all k}. The proof idea is that when the independence number outside $k$ independent core is small as well, randomly assigning the remaining vertices into $k$ parts gives the desired bound. 
\begin{proposition}\label{prop:fractional}
If $G$ is triangle-free, there exists a fractional allocation matrix $p=(p_{vj})$ satisfying
\[
p_{vj}\ge0,\qquad \sum_jp_{vj}=1,\qquad \sum_vp_{vj}=n/k,
\]
such that every column satisfies
\begin{equation}\label{eq:fractional}
Q(\vec{p_j})\le\frac{a_k(G)(n-a_k(G))}{k^2}
\le\frac{n^2}{k(k+1)^2}.
\end{equation}
\end{proposition}
\begin{proof}
Apply Lemma~\ref{lem:packing} and put $\vec{p_j}=\vec{x_j}+\vec{y}/k$. Each column has mass $a+(n-ka)/k=n/k$.
Every neighborhood has $\vec{y}$-weight at most $a$, so the bilinear cross-edge weight satisfies
\[
B(\vec{x_j},\vec{y})=\sum_{uv\in E(G)}(x_{j,u}y_v+x_{j,v}y_u)
=\sum_vx_{j,v}\sum_{u\in N(v)}y_u\le a^2.
\]
Since $Q(\vec{x_j})=0$, Lemma~\ref{lem:edge} gives
\[
Q(\vec{p_j})=\frac{B(\vec{x_j},\vec{y})}k+\frac{Q(\vec{y})}{k^2}
\le\frac{a^2}{k}+\frac{a(n-ka-a)}{k^2}
=\frac{a(n-a)}{k^2}.
\]
Finally, $a\le n/(k+1)\le n/2$, and $a(n-a)$ is increasing on $[0,n/2]$. The identity for $B$
also holds when the fractional supports overlap.
\end{proof}

\subsection{Rounding a fractional partition}
In this section, we shall convert the fractional vertex-weight version of \cref{thm-balanced partition-all k}, say \cref{prop:fractional}, to a balanced $k$-partition of ordinary graph with an error term $O_k(n)$. 
\begin{lemma}\label{lem:round}
Suppose $k\mid n$, $G$ is triangle-free, and $P=(\vec{p_1},\dots,\vec{p_{k}})$ is any nonnegative matrix with row sums one and column sums $n/k$. There is an actual balanced $k$-partition satisfying, for each part,
\begin{equation}\label{eq:round}
e(G[V_j])\le Q(\vec{p_j})+\frac{(k-1)(2k+1)}{k}n.
\end{equation}
\end{lemma}
\begin{proof}
A row (or, we may say a vertex) is fractional if it has at least two positive coordinates. If the fractional vertices contain an independent set of size $2k-1$, select two positive coordinates in each of its rows and allow one to increase while the other decreases. This gives $2k-1$ variables. 
Preserving the first $k-1$ column sums gives at most $k-1$ homogeneous linear conditions.
And preserving the first $k-1$ edge forms $Q(\vec{p_j})$ imposes at most $k-1$ homogeneous linear conditions since the related fractional vertices are independent. These impose at most $2k-2$ homogeneous linear conditions totally. 
A nonzero feasible direction therefore exists.
Choose its sign so that the last edge form does not increase. All row sums and the last column
sum are preserved automatically.

Move in this direction until a positive coordinate reaches zero, maintaining nonnegativity and
never activating a zero coordinate. The number of positive coordinates strictly decreases.
After finitely many steps, the remaining fractional vertex set $F$ has independence number at
most $2k-2$, and no edge form has increased.

A triangle-free graph $H$ with independence number at most $r$ has at most $r(r+3)/2$
vertices. We prove by induction on $r$. The case $r=0$ is immediate. For $r\ge1$ and a vertex
$v$, its neighborhood has size at most $r$, and every independent set outside $\{v\}\cup N(v)$ can be enlarged by adding $v$. Hence the remaining graph has independence number at
most $r-1$. Thus
\[
|V(H)|\le r+1+\frac{(r-1)(r+2)}2=\frac{r(r+3)}2.
\]
Consequently $|F|\le (k-1)(2k+1)$. All the vertices in $F^c$ are assigned integrally, and each remaining
column quota is a nonnegative integer. Assign $F$ arbitrarily according to these quotas. In
any final part, the number of edges with at least one endpoint in its newly assigned vertices
is at most $\frac{n}{k}|F|\leq\frac{(k-1)(2k+1)}{k}n $, whereas the previous fractional contribution was nonnegative. This
proves~\eqref{eq:round}.
\end{proof}

Combining Proposition~\ref{prop:fractional}
with Lemma~\ref{lem:round} yields
\begin{equation}\label{eq:adaptive}
F_k(G)\le\frac{a_k(G)(n-a_k(G))}{k^2}+\frac{(k-1)(2k+1)}{k}n.
\end{equation}

\section{Graphs with a bipartite remainder}\label{sec:bipartite}
We prove the exact bound for graphs that become bipartite after a bounded number of vertex deletions. We treat complete bipartite remainders first, then allow arbitrary missing edges between the two sides.

\subsection{Complete bipartite remainders}
\begin{lemma}\label{lem:complete}
Let $G$ be triangle-free, let $k(k+1)\mid n$, and suppose that deleting a set $X$ of $q$ vertices leaves a complete bipartite graph with shores $A,B$. If
\[
\frac n{k(k+1)}\ge\max\{q,\lceil q^2/4\rceil\},
\]
then $F_k(G)\le\frac{n^2}{k(k+1)^2}$.
\end{lemma}
\begin{proof}
If $\lfloor|A|/(\frac{n}{k+1})\rfloor+\lfloor|B|/(\frac{n}{k+1})\rfloor\ge k$, choose $k$ disjoint independent cores of size $\frac{n}{k+1}$ and apply \cref{lem:edge}. Otherwise, since $0<q\le \frac{n}{k(k+1)}$ and the remainders of the two shore sizes modulo $\frac{n}{k+1}$ sum to $\frac{2}{k+1}n-q>\frac{n}{k+1}$, we have the sum of the two floors is exactly $k-1$. Hence there are an integer $1\le i\le k$ and positive integers $\rho,\sigma$ such that
\[
|A|=\frac{i}{k+1}n-\rho,\qquad |B|=\frac{k+1-i}{k+1}n-\sigma,
\qquad \rho+\sigma=q.
\]

Let $X_A$ consist of the vertices in $X$ with no neighbor in $A$, and let $X_B=X\setminus X_A$. Since all edges between $A$ and $B$ are present, triangle-freeness implies that every vertex in $X_B$ has no neighbor in $B$. Either $|X_A|\ge\rho$ or $|X_B|\ge\sigma$. 
By exchanging the shores and redefining these two classes if necessary, we may assume the former $|X_A|\ge\rho$. Choose $U\subseteq X_A$ of size $\rho$, and put $V=X\setminus U$. It follows that $|V|=\sigma$.

In the distinguished part $C\cup D$, let $C$ consist of $\frac{n}{k+1}-\rho$ vertices of $A$ together with $U$, and take $D$ to consist of $\frac{n}{k(k+1)}-\sigma$ vertices of $B$ together with $V$. Form $i-1$ further parts, each containing $\frac{n}{k+1}$ vertices of $A$ and $\frac{n}{k(k+1)}$ vertices of $B$, and $k-i$ parts of size $\frac{n}{k}$ lying entirely in $B$. The numbers of vertices used from the two shores are
exactly
\[
(\frac{n}{k+1}-\rho)+\frac{i-1}{k+1}n=|A|,
\quad(\frac{n}{k(k+1)}-\sigma)+\frac{i-1}{k(k+1)}n+\frac{k-i}{k}n=|B|.
\]
All parts other than the distinguished one satisfy the required bound, so it remains to estimate the number of edges in $C\cup D$.

We have $e(C)=e(U)$ since $U\subseteq X_A$. If $U$ is independent, then $C$ is an independent core and \cref{lem:edge} applies. Otherwise, fix an edge in $U$. The edges within $D$ satisfy
\[
e(D)\le |V\cap X_A|(\frac{n}{k(k+1)}-\sigma)+e(V).
\]
Between $C$ and $D$, the pairs in $(A\cap C)\times(V\cap X_A)$ give $(\frac{n}{k+1}-\rho)|V\cap X_A|$ nonedges. Moreover, each vertex of $D$ is nonadjacent to at least one endpoint of the fixed edge in $U=C\setminus A$, giving at least $\frac{n}{k(k+1)}$ additional nonedges. These two sets of nonedges are disjoint, so
\[
e(C,D)\le \frac{n^2}{k(k+1)^2}-(\frac{n}{k+1}-\rho)|V\cap X_A|-\frac{n}{k(k+1)}.
\]
Adding these estimates gives
\begin{align*}
    e(C\cup D)&\le\frac{n^2}{k(k+1)^2}-\frac{n}{k(k+1)}-|V\cap X_A|\bigl(\frac{k-1}{k(k+1)}n-\rho+\sigma\bigr)+e(U)+e(V)\\
    &\le\frac{n^2}{k(k+1)^2}-\frac{n}{k(k+1)}+\lfloor q^2/4\rfloor\\
    &\le\frac{n^2}{k(k+1)^2}.
\end{align*}
The expression in parentheses is nonnegative because $\frac{n}{k(k+1)}\ge q\ge\rho$. The bound on $e(U)+e(V)$ follows by applying Mantel's theorem.
\end{proof}

\subsection{Arbitrary bipartite remainders}
\begin{theorem}\label{thm:bipdel}
Fix $k\ge2$ and an integer $q\ge0$. There exists $N_0(k,q)$ such that every triangle-free graph of order $n\ge N_0(k,q)$ with $k(k+1)\mid n$ satisfies $F_k(G)\le\frac{n^2}{k(k+1)^2}$ whenever deleting at most $q$ vertices makes it bipartite.

For $q=0$, the assertion holds at every order satisfying the divisibility condition. For $q\ge1$, we may take
\begin{align}
R&=32q(k+1)^4,\qquad Q=q(R+1),\notag\\
N_0(k,q)&=k(k+1)\max\{4q(k+1),Q,\lceil Q^2/4\rceil\}.\label{eq:N0}
\end{align}
\end{theorem}
\begin{proof}
The case $q=0$ follows from the independent-core construction for bipartite graphs. Assume henceforth that $q\ge1$. Enlarge the deletion set to exactly $q$ vertices if necessary. Write $X$ for this deletion set and $A,B$ for the two independent sides of $G-X$.

For $x\in X$, put $r_x=\min\{d_A(x),d_B(x)\}$, and let $r=\max_xr_x$. Assign each $x$ to a shore in which it has fewer neighbors, breaking ties arbitrarily. This gives two augmented shores $A^*,B^*$ covering the entire vertex set. The total number $E$ of edges within these two shores satisfies
\begin{equation}\label{eq:internalE}
E=e(G[A^*])+e(G[B^*])\le qr+\binom q2\le qr+q^2/2.
\end{equation}

\textbf{Case 1.} Suppose $r\le R$. For each $x$, move all of its neighbors in its assigned original shore into the exceptional set, and let $Z$ be the union of these neighborhoods. The enlarged exceptional set $X'=X\cup Z$ has size at most $Q$. Add all missing edges between $A'=A\setminus Z$ and $B'=B\setminus Z$, obtaining a graph $H$.

The graph $H$ is still triangle-free. Any newly created triangle would contain a newly added edge between $A'$ and $B'$. Its third vertex cannot belong to the original set $A\cup B$, because the original bipartite graph has no edges within either shore and no such edges were added. Nor can the third vertex belong to the original set $X$, because each such vertex has no neighbor in one of $A',B'$. The threshold in \eqref{eq:N0} therefore allows us to apply Lemma~\ref{lem:complete} to $H$, whose remainder $H-X'$ is complete bipartite. Deleting the added edges gives the desired conclusion for $G$.

\textbf{Case 2.} Suppose $r>R$. Choose an exceptional vertex $x\in X$ attaining $r$, and put $A_x=N(x)\cap A$ and $B_x=N(x)\cap B$. Both sets have size at least $r$, and every pair in $A_x\times B_x$ is a nonedge, since an edge between them would form a triangle with $x$.

First take an balanced partition satisfying the target bound for the complete bipartite graph with shores $A^*,B^*$. Such a partition exists by the independent-core construction for bipartite graphs. Let $a_j,b_j$ be the shore quotas of its parts. Then
\[
a_j+b_j=\frac{n}{k},\qquad\sum_ja_j=|A^*|,\quad\sum_jb_j=|B^*|,
\qquad a_jb_j\le\frac{n^2}{k(k+1)^2}.
\]
Redistribute the vertices within $A^*$ so that the $j$th part contains at least
\[
\frac{a_j|A_x|}{|A^*|}-1
\]
vertices of $A_x$. To do this, round the proportional quotas down and then add $1$ to selected quotas with nonzero fractional parts until their sum is exactly $|A_x|$. Each resulting quota remains between $0$ and $a_j$. Fill the remaining positions with vertices of $A^*\setminus A_x$. Independently carry out the analogous redistribution within $B^*$.

If $a_jb_j\ge\frac{n^2}{2k(k+1)^2}$, then $a_j,b_j\ge\frac{n}{2(k+1)^2}$. Since each shore has at most $n$ vertices, this part contains at least $\frac{r}{2(k+1)^2}-1$ vertices from each of $A_x$ and $B_x$. The choice $R=32q(k+1)^4$, together with $r>R$, implies $r\ge 32q(k+1)^4\geq 32(k+1)^4$ and $r\ge q/2$, and gives
\[
(\frac{r}{2(k+1)^2}-1)^2\ge\frac{r^2}{16(k+1)^4}\ge2qr\ge qr+q^2/2\ge E\ge e(A^*)+e(B^*).
\]
Thus the missing cross-shore edges in this part suffice to offset all edges within the two augmented shores. Its actual edge count is therefore at most $a_jb_j\le\frac{n^2}{k(k+1)^2}$.

If $a_jb_j<\frac{n^2}{2k(k+1)^2}$, then $r\le n$ and the bound $n\ge4qk(k+1)^2$ supplied by \eqref{eq:N0} give
\[
E\le qn+q^2/2\le2qn\le\frac{n^2}{2k(k+1)^2}.
\]
This part also contains at most $\frac{n^2}{k(k+1)^2}$ edges. Every part still has exactly $\frac{n}{k}$ vertices, completing the proof.
\end{proof}

\section{Proof of \cref{thm-balanced partition-all k}}\label{sec:mainproof}
We now prove part (1) of Theorem~\ref{thm-balanced partition-all k}. Throughout this section, all asymptotic notation refers to a sequence of graphs with $k$ fixed. We write $f=\omega(n)$ when $f/n\to\infty$. Constants in $O(n)$ may depend on $k$ and the selected subsequence and are uniform in $n$ along that subsequence.

\subsection{Packing large independent sets}
Suppose, for a contradiction, that for some fixed $k\ge2$ there is a sequence of counterexamples whose orders tend to infinity and satisfy $k(k+1)\mid n$. Along this sequence, write $a=a_k(G)$ and $\delta=\frac{n}{k+1}-a\ge0$. By~\eqref{eq:adaptive},
\begin{align*}
    F_k(G)&\leq \frac{a_{k}(G)(n-a_{k}(G))}{k^2}+\frac{(k-1)(2k+1)}{k}n\\
    &=\frac{(\frac{n}{k+1}-\delta)(\frac{k}{k+1}n+\delta)}{k^2}+\frac{(k-1)(2k+1)}{k}n\\
    &=\frac{n^2}{k(k+1)^2}-\frac{\delta(\frac{k-1}{k+1}n+\delta)}{k^2}+\frac{(k-1)(2k+1)}{k}n.
\end{align*}
Since $F_k(G)>\frac{n^2}{k(k+1)^2}$, we have
\[
\delta \frac{k-1}{k+1}n\leq\delta(\frac{k-1}{k+1}n+\delta)<k(k-1)(2k+1)n,
\]
and thus
\begin{equation}\label{eq:deltabound}
\delta<k(k+1)(2k+1).
\end{equation}
Fix an integer $d=d(k)$ larger than the right-hand side. For sufficiently large $n$, we have $t=\frac{n}{k+1}-d>0$ and $a= \frac{n}{k+1}-\delta>\frac{n}{k+1}-d=t$.

Let $S_0,\ldots,S_k$ be the supports of a fractional packing with common mass $a$. The union of the supports with indices in $J$ contains at least $a|J|\ge t|J|$ vertices for every $J\subseteq\{0,\ldots,k\}$, since each vertex has total capacity one. Give each index $i$ exactly $t$ slots, each with neighborhood $S_i$. Any family of slots belonging to the indices in $J$ has at most $t|J|$ members and at least $t|J|$ neighbors, where $J$ consists of the indices represented in the family. By Hall's theorem~\cite{1935-hall}, the slots have distinct representatives. Those assigned to each index form pairwise disjoint independent sets
\begin{equation}\label{eq:classes}
C_0,C_1,\ldots,C_k,\qquad |C_i|=t=\frac{n}{k+1}-d.
\end{equation}
The remaining set $X$ has size exactly
\[
q=(k+1)d,
\]
which is independent of $n$ since $k$ is fixed and $d$ only depends on $k$.

\subsection{Critical classes and their union}
For $1\le i\le k$, define the number of missing edges
\[
D_i=t^2-e(C_i,C_0)\ge0.
\]
Pass to a subsequence on which every $D_i/n$ converges in the extended interval $[0,\infty]$. Let $J$ be the set of indices with finite limits, and put $r=|J|$. Thus $D_i=O(n)$ for $i\in J$, whereas $D_i=\omega(n)$ for $i\notin J$.

If $r=0$, use the fractional parts
\[
\vec{p_i}=\mathbf{1}_{C_i}+\frac1k\mathbf{1}_{C_0}+\frac1k\mathbf{1}_X.
\]
Every row (corresponding to the quota of each vertex) sums to $1$ and every column (corresponding to the quota of each parts in a fractional balanced $k$-partition) has mass $n/k$.
Throughout the proof a fraction of a set gives that same fraction of each of its vertices to the specified part.
Note that taking a fractional proportion of a set is equivalent to selecting the vertices in that set with probability equal to that proportion, and that the weighted-edge estimate \(Q(\vec{p})\) equals the corresponding expectation.
Since $|X|$ is fixed, we have for the $i$-th part
\[
Q(\vec{p_i})=\frac{t^2-D_i}{k}+O(n)\le\frac{n^2}{k(k+1)^2}-\omega(n).
\]
This margin absorbs the linear error $O(n)$ in Lemma~\ref{lem:round}, yielding an exact partition and a contradiction. We may therefore assume that $r\ge1$.

Set
\[
C_J=\bigcup_{i\in J}C_i,\qquad |C_J|=rt,\qquad
D_J=rt^2-e(C_J,C_0)=\sum_{i\in J}D_i=O(n).
\]
The set $C_J$ need not be independent, but $e(C_J)=O(n)$. Indeed, the average degree into $C_J$ of vertices in $C_0$ is at least $|C_J|-O(1)$, and the $O(1)$ vertices outside an independent neighborhood in $C_J$ are incident to at most $O(n)$ edges.

For each noncritical class $C_l$, where $l\notin J$, also define
\[
M_l=rt^2-e(C_J,C_l)\ge0.
\]
Pass to a further subsequence on which every $M_l/n$ has either a finite or an infinite limit.
The following two cases are exhaustive.

\subsection{Exchanging mass between classes}
Suppose there is a noncritical class $C_l$, $l\in [k]\setminus J$, such that
\[
D_l=t^2-e(C_0,C_l)=\omega(n),\qquad
M=rt^2-e(C_J,C_l)=\omega(n).
\]
Write $e(C_0,C_l)=t^2-D_l$. We claim that
\begin{equation}\label{eq:rectangle}
e(C_J,C_l)+r e(C_0,C_l)\le rt^2+D_J.
\end{equation}
This claim is intuitive since $E(C_0,C_J)$ is dense, and the vertices in $C_l$ are not able to have considerable neighborhoods in $C_0$ and $C_J$ simultaneously. For every $v\in C_l$, all pairs in $N_{C_J}(v)\times N_{C_0}(v)$ are missing edges between $C_J$ and $C_0$.
Hence $d_{C_J}(v)d_{C_0}(v)\le D_J$. Put $x=d_{C_J}(v)/(rt)$ and $y=d_{C_0}(v)/t$. Both lie in $[0,1]$, so
$x+y\le1+xy$ gives
\[
d_{C_J}(v)+r d_{C_0}(v)\le rt+D_J/t.
\]
Summing over the $t$ vertices of $C_l$ proves~\eqref{eq:rectangle}. 
By substituting $e(C_J,C_l)=rt^2-M$ and $e(C_0,C_l)=t^2-D_l$ into \eqref{eq:rectangle}, we obtain two immediate consequences:
\begin{equation}\label{eq:Mrelation}
e(C_0,C_l)\le\frac{M+D_J}{r},\qquad
M+rD_l\ge rt^2-D_J.
\end{equation}

Choose
\begin{equation}\label{eq:epsilon}
\varepsilon=\min\left\{\frac{r}{2k},\frac{D_l}{2(k-1)t^2}\right\}>0.
\end{equation}
We first redistribute the masses of entire classes in $G-X$. Each critical part receives the vector
\begin{equation}\label{eq:criticalvector}
\vec{z}=\frac1r\mathbf{1}_{C_J}+\left(\frac1k-\frac\varepsilon r\right)\mathbf{1}_{C_0}
  +\frac\varepsilon r\mathbf{1}_{C_l}.
\end{equation}
The part corresponding to $C_l$ receives
\begin{equation}\label{eq:donorvector}
\vec{z_{l}}=(1-\varepsilon)\mathbf{1}_{C_l}+\left(\frac1k+\varepsilon\right)\mathbf{1}_{C_0}.
\end{equation}
The other noncritical parts keep $\vec{z_i}=\mathbf{1}_{C_i}+\mathbf{1}_{C_0}/k$ for $i\in [k]\setminus (J\cup \{l\})$.

All coefficients are nonnegative, since $\varepsilon\le r/(2k)\le1/2$. Each vertex still has
total allocation $1$. The $r$ critical parts share $C_J$ equally and receive a total fraction
$\varepsilon$ of each vertex of $C_l$. In return, the part containing the remaining fraction
$1-\varepsilon$ of $C_l$ receives an additional fraction $\varepsilon$ of each vertex of $C_0$.
Every part still has mass exactly $(k+1)t/k$. Finally, adding $\mathbf{1}_X/k$ to every part
gives a fractional balanced partition with column mass $n/k$.

For now, omit $X$. Since $C_0$ and $C_l$ are independent, the edge weight of part corresponding to $C_l$ in~\eqref{eq:donorvector} satisfies
\begin{align}
Q(\vec{z_{l}})
&=(1-\varepsilon)(1/k+\varepsilon)e(C_0,C_l)\notag\\
&\le\frac{e(C_0,C_l)}{k}+\frac{k-1}{k}\varepsilon e(C_0,C_l)\notag\\
&\le\frac{e(C_0,C_l)}{k}+\frac{k-1}{k}\varepsilon t^2
\le\frac{t^2}{k}-\frac{D_l}{2k}
=\frac{t^2}{k}-\omega(n).\label{eq:donorcost}
\end{align}
The edge weight of each other noncritical part $Q(\vec{z_i})$ has margin $D_i/k=\omega(n)$. Adding back $X/k$ increases the edge weight of each column by at most $O(n)$ and makes its mass exactly $n/k$.

For each critical part, retaining the contribution from edges inside $C_J$ gives the exact expansion
\begin{align}
Q(\vec{z})
=\frac{e(C_J)}{r^2}+\frac{e(C_J,C_0)}{rk}+\frac\varepsilon{r^2}\left(e(C_J,C_l)-e(C_J,C_0)+\frac rk e(C_0,C_l)\right)
-\frac{\varepsilon^2}{r^2}e(C_0,C_l).\label{eq:criticalexpand}
\end{align}
Recall that the first two terms are at most $t^2/k+O(n)$. Substituting
$e(C_J,C_l)=rt^2-M$, $e(C_J,C_0)=rt^2-D_J$, and~\eqref{eq:Mrelation}, the expression in parentheses is
at most
\[
D_J-M+\frac{M+D_J}{k}
=-\frac{k-1}{k}M+\frac{k+1}{k}D_J.
\]
Since $\varepsilon$ is bounded and $D_J=O(n)$, it follows that
\begin{equation}\label{eq:criticalgain}
Q(\vec{z})\le\frac{t^2}{k}+O(n)-\frac{k-1}{kr^2}\varepsilon M.
\end{equation}

Even when $\varepsilon$ tends to zero, we have
\begin{equation}\label{eq:omegagain}
\varepsilon M=\omega(n).
\end{equation}
Indeed, by~\eqref{eq:Mrelation} and $t=\Theta(n)$, for sufficiently large $n$ we have $M+rD_l\ge
rt^2/2$. Hence $M\ge rt^2/4$ or $D_l\ge t^2/4$. Therefore
\[
\frac{MD_l}{t^2}\ge\frac14\min\{M,D_l\}=\omega(n).
\]
Substituting this into
\[
\varepsilon M=\min\left\{\frac{rM}{2k},\frac{MD_l}{2(k-1)t^2}\right\}
\]
proves~\eqref{eq:omegagain}. Thus every critical part and the part corresponding to $C_l$ have a margin of $\omega(n)$. 

Hence every final column satisfies $Q(\vec{p_j})\le\frac{n^2}{k(k+1)^2}-\omega(n)$. Applying Lemma~\ref{lem:round} gives an actual balanced partition with at most $\frac{n^2}{k(k+1)^2}$ edges in every part, a contradiction.

\subsection{Obtaining a bipartite remainder}
It remains to consider the case in which every noncritical class $C_l$ satisfies $M_l=e(C_J,C_l)=O(n)$. This includes $r=k$, when there are no noncritical classes. Set
\[
U=C_J,\qquad V=C_0\cup\bigcup_{i\notin J}C_i.
\]
The sets $U,V$ are disjoint and cover $G-X$, each has $\Theta(n)$ vertices, and their total number of missing cross edges is
\begin{equation}\label{eq:bipmissing}
M_*=|U||V|-e(U,V)=D_J+\sum_{i\notin J}M_{i}=O(n).
\end{equation}
Let $B_U$ consist of the vertices in $U$ whose degree into $V$ is at most $|V|/2$, and let $B_V$ consist of the vertices in $V$ whose degree into $U$ is at most $|U|/2$.
By~\eqref{eq:bipmissing},
\[
|B_U|\le\frac{2M_*}{|V|}=O(1),\qquad
|B_V|\le\frac{2M_*}{|U|}=O(1).
\]
The remaining vertices on each side form an independent set. Indeed, two vertices each adjacent to more than half the opposite side have a common neighbor there, so triangle-freeness prevents them from being adjacent. Consequently, $G-(X\cup B_U\cup B_V)$ is bipartite, and the number of actual vertices deleted is uniformly bounded along the sequence. Theorem~\ref{thm:bipdel} therefore gives an exact partition for all sufficiently large $n$, again a contradiction.

Both cases contradict the choice of the sequence. Hence the admissible orders of counterexamples are bounded for each fixed $k$, proving Theorem~\ref{thm-balanced partition-all k}.\hfill\qedsymbol

\section{The $\ell_p$-norm of balanced partition}\label{sec:lp-norm}
In this section, we shall prove a $\ell_p$-norm bound of balanced $k$-partition for sufficiently large $p\geq p(k)$. This result can be regarded as a corollary of the infinity norm bound. In the following two subsections we first prove a stability at the infinity norm, and then prove \cref{thm-lp-norm-for large p}.
\subsection{Stability at the infinity norm}
\begin{lemma}\label{lem-stability of infty norm}
    Fix $k\geq2$. For each $\e>0$, there exist $\eta>0$ and $N$ such that, if $k|n$, $n\geq N$, and $D_{k,\infty}^b(G)\geq \frac{n^2}{k(k+1)^2}-\eta n^2$, a maximum cut $A, B$ of the triangle-free graph $G$ satisfies 
    \[
    |A|,|B|\geq \frac{n}{2k(k+1)},\qquad|A||B|-e(A,B)\leq \e n^2.
    \]
\end{lemma}
\begin{proof}
It suffices to take a sequence of graph with vertices number $n\to\infty$ and $D^b_{k,\infty}\ge\frac{n^2}{k(k+1)^2}-o(n^2)$ and find the asserted cut with $o(n^2)$ missing cross edges on a subsequence. We first apply \cref{prop:fractional} and \cref{lem:round} to obtain a balanced $k$-partition satisfying \eqref{eq:adaptive}.
By \eqref{eq:adaptive}, we have $a/n\to1/(k+1)$. Put $t=\lfloor a\rfloor$. The supports of $k+1$ independent vectors realizing mass $a$ admit disjoint independent sets $C_0,\ldots,C_k$ of $t$ vertices, as in the proof of \cref{thm-balanced partition-all k} in Section \ref{sec:mainproof}. The remaining set $X$ has $o(n)$ vertices.

Pass to a subsequence on which every pair density $e(C_i,C_j)/t^2$ has a limit. Initially give part $i$ all of $C_i$ and a fraction $1/k$ of $C_0$. 
At the end, sharing $X$ equally gives a balanced fractional partition and changes each cost by $o(t^2)$. The initial limiting density, in units of $t^2$, are $\lim e(C_i,C_0)/t^2$. At least one of such limitation must equal $1$, or rounding would contradict the hypothesis.

Let $J$ index these classes of limiting density one to $C_0$, write $r=|J|$ and put $C_J=\bigcup_{i\in J}C_i$. The $C_J,C_0$ cut misses $D_J=o(t^2)$ edges and $e(C_J)=o(t^2)$. For the second assertion each edge within $C_J$ has an endpoint missing at least $t/2$ neighbors in $C_0$, so at most $2D_J/t=o(t)$ exceptional vertices meet all these edges.

Suppose a class $C_l$ with $l\notin J$ has a positive limiting missing-edge count to $C_J$ in units of $t^2$. Set
\[
  d=\lim e(C_0,C_l)/t^2<1,\qquad
  h=\lim e(C_J,C_l)/t^2<r.
\]
For each $w\in C_l$ the pairs between its two neighborhoods in $C_J,C_0$ are missing edges, so $d_{C_J}(w)d_{C_0}(w)\le D_J$. The inequality $x+y\le1+xy$ for $0\le x,y\le1$, applied with $x=d_{C_J}(w)/(rt)$ and $y=d_{C_0}(w)/t$, gives
\[
\frac{d_{C_J}(w)}{rt}+\frac{d_{C_0}(w)}{t}\leq 1+\frac{d_{C_J}(w)\cdot d_{C_0}(w)}{rt^2}\leq 1+\frac{D_J}{rt^2}, 
\]
and thus $h+rd\le r$ after summing and passing to the limit.

For a small positive $s$, give each of the $r$ parts indexed by $J$ the same column
\[
  \frac{1}{r}\mathbf1_{C_J}+(\frac{1}{k}-\frac{s}{r})\mathbf1_{C_0}+\frac{s}{r}\mathbf1_{C_l} .
\]
Give $C_l$'s own part $(1-s)\mathbf1_{C_l}+(\frac{1}{k}+s)\mathbf1_{C_0}$ and keep
the other columns. Row sums and column masses are preserved.
The $C_l$'s part has initial limiting density $d/k<1/k$, and it is still less than $1/k$ when $s$ is sufficiently small.
The limiting density of each of the $r$ altered parts is
\[
 \frac1k+\frac{s}{r^2}\bigl(h-r+\frac{rd}{k}\bigr)
              -\frac{s^2}{r^2}d .
\]
Its linear coefficient is strictly negative, since
$h-r+(r/k)d\le -(1-1/k)(r-h)<0$. For a fixed sufficiently small
$s>0$, all limiting costs are strictly below $1/k$. Restoring $X$ and
rounding by \cref{lem:round} gives the same contradiction.

Consequently $C_J$ is joined to every remaining class with $o(t^2)$ missing edges in total. Assign $X$ to the other shore. This gives a cut $U=C_J,V={C_J}^c$ with $o(n^2)$ missing cross edges.
And these two shores size $(\frac{i}{k+1}-o(1))n$ and $(\frac{k+1-i}{k+1}-o(1))n$ respectively. Any maximum cut $A,B$ also leaves only $o(n^2)$ internal edges, which implies $|A\mathbin{\triangle} U|=o(n)$. The lemma follows.
\end{proof}

\subsection{The $\ell_p$-norm for sufficiently large $p$}
Here we use \cref{lem-stability of infty norm} to prove \cref{thm-lp-norm-for large p}.
\begin{proof}[Proof of \cref{thm-lp-norm-for large p}]
We first record the lower bound $B_{k,p}(n)\ge\frac{n^2}{k(k+1)^2}-O_k(n)$, uniformly in $p$. Take a complete bipartite graph with smaller shore of size $a=\lfloor n/(k+1)\rfloor$. Denote its occupancies in the $k$ parts by $x_i$. If some $x_i\ge \frac{n}{k}-a$, then $\frac{n}{k}-a\le x_i\le a$, so $x_i(\frac{n}{k}-x_i)\ge a(\frac{n}{k}-a)=\frac{n^2}{k(k+1)^2}+O_k(n)$. Otherwise $x_i(\frac{n}{k}-x_i)\ge ax_i$ for every $i$, and the largest entry is at least $\frac{a^2}{k}=\frac{n^2}{k(k+1)^2}+O_k(n)$.

Let $A,B$ be a maximum cut of a triangle-free graph, with shore sizes $a,b\ge \frac{1}{2k(k+1)}n$. Put $D=ab-e(A,B)$ and $E=e(A)+e(B)$. Moving a single vertex across a maximum cut shows that its degree into its own shore is at most its degree across the cut. All pairs between these two neighborhoods are missing cross edges. Hence every vertex has own-shore degree at most $\sqrt D$. Moreover, each internal edge of $A$ has an endpoint of cross degree at most $b/2$, since the two endpoints have disjoint neighborhoods in $B$. The number of such vertices is at most $2D/b$. Applying the same argument on the other shore gives
\begin{equation}\label{eq:transfer-internal}
 E\le 2D\sqrt D\,(1/a+1/b)\le 8k(k+1)D\sqrt{D/n^2}.
\end{equation}

Choose $\varepsilon>0$ so that $\sqrt\varepsilon\le\frac{1}{32k^3(k+1)^3}$. By \cref{lem-stability of infty norm}, being within a sufficiently small fixed multiple of $\frac{n^2}{k(k+1)^2}$ in the infinity norm guarantees a maximum cut with $a,b\ge \frac{1}{2k(k+1)}n$ and $D\le\varepsilon n^2$.
Choose $p_0(k)$ sufficiently large for this conclusion to apply whenever $D^b_{k,p}(G)\ge B_{k,p}(n)$ and $p\ge p_0(k)$. Indeed,
\[
D^b_{k,\infty}(G)\ge k^{-1/p}D^b_{k,p}(G)\ge k^{-1/p}\bigl(\frac{n^2}{k(k+1)^2}-O_k(n)\bigr),
\]
and $k^{-1/p}\to1$ as $p\to\infty$. Fix such a finite $p$ and a graph satisfying $D^b_{k,p}(G)\ge B_{k,p}(n)$. For its indicated maximum cut,
\eqref{eq:transfer-internal} gives
\[
k^{1/p}E\le8k^{1+1/p}(k+1)D\sqrt{D/n^2}\leq 8k^{1+1/p}(k+1)\sqrt{\e}\cdot D\leq \frac{1}{4k(k+1)^2}D.
\]

Take optimal integer shore quotas $u_i,v_i$ for a balanced partition of
$K_{a,b}$. Thus $u_i+v_i=\frac{n}{k}$ and
$\|(u_i v_i)\|_p\le B_{k,p}(n)$. Give each vertex of $A$ fractional
allocation $u_i/a$ to part $i$, and each vertex of $B$ allocation
$v_i/b$. The edge weight in part $i$ equals
\[
 \frac{u_i}{a}\cdot\frac{v_i}{b}(ab-D)+(\frac{u_i}{a})^2e(A)+(\frac{v_i}{b})^2e(B).
\]
The triangle inequality and \cref{lem:round} yield
\[
 B_{k,p}(n)\le D^b_{k,p}(G)\le (1-\frac{D}{ab})B_{k,p}(n)+k^{1/p}E+O_k(n)
              \le B_{k,p}(n)-\frac{1}{4k(k+1)^2} D+O_k(n).
\]
Here $\frac{B_{k,p}(n)}{ab}\ge\frac{1}{2k(k+1)^2}$. Our assumption on $G$ now forces $D=O_k(n)$. It follows from \eqref{eq:transfer-internal} that $E=O_k(D/\sqrt n)$.

We keep the integer quotas and sample a uniform allocation on each shore, independently. In part $i$, let $Z_i$ count missing cross edges and let $H_i$ count internal-shore edges. Then $\mathbb{E} Z_i=\frac{u_i}{a}\frac{v_i}{b}\cdot D$ and $\sum_iH_i\le E$ in every realization. For $0\le z\le q$, convexity gives $(q-z)^p\le q^p-q^{p-1}z$. Consequently
\begin{align*}
 \mathbb{E}\sum_i(u_iv_i-Z_i+H_i)^p&\leq \mathbb{E}\sum_{i}((u_i v_i+H_i)^p-(u_iv_i+H_i)^{p-1}Z_i)\\
 &= \mathbb{E}\sum_{i}((u_iv_i)^p-(u_iv_i+H_i)^{p-1}Z_i +(u_i v_i+H_i)^p-(u_iv_i)^p)\\
 &\leq \mathbb{E}\sum_{i}((u_iv_i)^p-(u_iv_i)^{p-1}Z_i +(u_i v_i+H_i)^p-(u_iv_i)^p)\\
 &\leq (1-\frac{D}{ab})(B_{k,p}(n))^{p}+\mathbb{E}\sum_{i}((u_i v_i+H_i)^p-(u_iv_i)^p)\\
 &\leq (1-\frac{D}{ab})(B_{k,p}(n))^{p}+\mathbb{E}\sum_i H_i\cdot p(u_iv_i+H_i)^{p-1}\\
 &\leq (1-\frac{D}{ab})(B_{k,p}(n))^{p}+p(\frac{n^2}{k^2}+E)^{p-1}E.
\end{align*}
If $D>0$, the subtracted term is at least
$(2k(k+1)^2)^p n^{2p-2}D$, whereas the last term is
$O_{k,p}(n^{2p-2}D/\sqrt n)$. For sufficiently large $n$ the
expectation is strictly below $B_{k,p}(n)^p$, contradicting the
assumption on $G$. Thus $D=0$, and \eqref{eq:transfer-internal} gives
$E=0$. The graph is $K_{a,b}$ and attains the bipartite maximum.
Conversely every complete bipartite graph attaining that maximum is an
admissible triangle-free graph.
\end{proof}

\section{Concluding remarks}
\subsection{The omitted proof of \cref{thm-balanced partition-all k}}
From Section \ref{sec:prelim} to Section \ref{sec:mainproof}, we prove the part (i) of \cref{thm-balanced partition-all k}.
All results in \cref{sec:prelim} carry over to the case \(k\mid n\). In \cref{sec:bipartite}, the corresponding extremal bound for \(n\) satisfying \(k(k+1)\nmid n\) can be obtained similarly by modifying the parameter settings in \cref{lem:complete,thm:bipdel}. In Section \ref{sec:mainproof}, all but the last subsection derive a balanced $k$-partition with margin $\omega(n)$. In the last subsection, the proof is ended by applying \cref{thm:bipdel} to get the modified bound. Hence all the proof from Section \ref{sec:prelim} to Section \ref{sec:mainproof} can be used to show the part (ii) of \cref{thm-balanced partition-all k}.

\subsection{A stronger form of stability at infinity norm}
It can be read from the proof of \cref{lem-stability of infty norm} that the following stronger form of stability at infinity norm can be obtained. And we simply record it here.
\begin{theorem}
Fix $k\geq2$. For each $\e>0$, there exist $\eta>0$ and $N$ such that, if $k|n$, $n\geq N$, and $D_{k,\infty}^b(G)\geq \frac{n^2}{k(k+1)^2}-\eta n^2$, a maximum cut $A, B$ of the triangle-free graph $G$ satisfies there is an integer $i\in\{1,\dots,k\}$ such that
    \[
    \left||A|-\frac{i}{k+1}n\right|\leq \e n,\quad\left||B|-\frac{k+1-i}{k+1}n\right|\leq \e n,\qquad|A||B|-e(A,B)\leq \e n^2.
    \]    
\end{theorem}

\subsection{Non-bipartite extremal graph for infinity norm}
\begin{figure}
    \centering
    \begin{subfigure}[b]{0.45\textwidth}
        \centering
\begin{tikzpicture}[scale=1]

\node [circle, fill=black, inner sep=0pt, minimum size=4pt] (v1) at (-2,2) {};
\node [circle, fill=black, inner sep=0pt, minimum size=4pt] (v2) at (-2,-0.5) {};

\draw  (0.5,-0.5) node (v20) {} ellipse (2 and 0.5);

\draw  (v1) edge (v2);
\coordinate (v4) at (-1,-0.5);
\coordinate (v5) at (-0.5,-0.5);
\coordinate (v6) at (0,-0.5);
\coordinate (v7) at (0.5,-0.5);
\coordinate (v8) at (1,-0.5);
\coordinate (v9) at (1.5,-0.5);
\coordinate (v10) at (2,-0.5);
\coordinate (v11) at (0,2);
\coordinate (v12) at (0.5,2);
\coordinate (v13) at (1,2);
\coordinate (v14) at (1.5,2);
\coordinate (v15) at (2,2);

\draw  (1,2) node (v21) {} ellipse (1.5 and 0.5);
\node [circle, fill=black, inner sep=0pt, minimum size=4pt] (v3) at (-1,2) {};
\draw  (v1) edge (v3);
\draw  (v3) edge (v4);
\draw  (v3) edge (v5);
\draw  (v3) edge (v6);
\draw  (v3) edge (v7);
\draw  (v3) edge (v8);
\draw  (v3) edge (v9);
\draw  (v3) edge (v10);
\draw  (v2) edge (v11);
\draw  (v2) edge (v12);
\draw  (v2) edge (v13);
\draw  (v2) edge (v14);
\draw  (v2) edge (v15);
\draw  (v15) edge (v10);
\draw  (v14) edge (v9);
\draw  (v13) edge (v8);
\draw  (v12) edge (v7);
\draw  (v11) edge (v6);
\draw  (v11) edge (v5);
\draw  (v4) edge (v11);
\draw  (v11) edge (v7);
\draw  (v11) edge (v8);
\draw  (v11) edge (v9);
\draw  (v11) edge (v10);
\draw  (v12) edge (v4);
\draw  (v12) edge (v5);
\draw  (v12) edge (v6);
\draw  (v12) edge (v8);
\draw  (v12) edge (v10);
\draw  (v13) edge (v4);
\draw  (v13) edge (v5);
\draw  (v13) edge (v7);
\draw  (v13) edge (v6);
\draw  (v13) edge (v10);
\draw  (v13) edge (v9);
\draw  (v14) edge (v4);
\draw  (v14) edge (v5);
\draw  (v14) edge (v7);
\draw  (v14) edge (v6);
\draw  (v14) edge (v10);
\draw  (v14) edge (v8);
\draw  (v15) edge (v9);
\draw  (v15) edge (v8);
\draw  (v15) edge (v7);
\draw  (v15) edge (v6);
\draw  (v15) edge (v5);
\draw  (v15) edge (v4);
\node at (1,3) {$\frac{1}{6}n-3$};
\node at (0.5,-1.5) {$\frac{5}{6}n$};
\node at (3,2) {$A$};
\node at (3,-0.5) {$B$};

\node at (-2,-1) {$w$};
\node at (-2,2.5) {$u$};
\node at (-1,2.5) {$v$};
\end{tikzpicture}
\end{subfigure}
\caption{Non-bipartite extremal examples}
\label{fig:Non-bipartite extremal graph}
\end{figure}
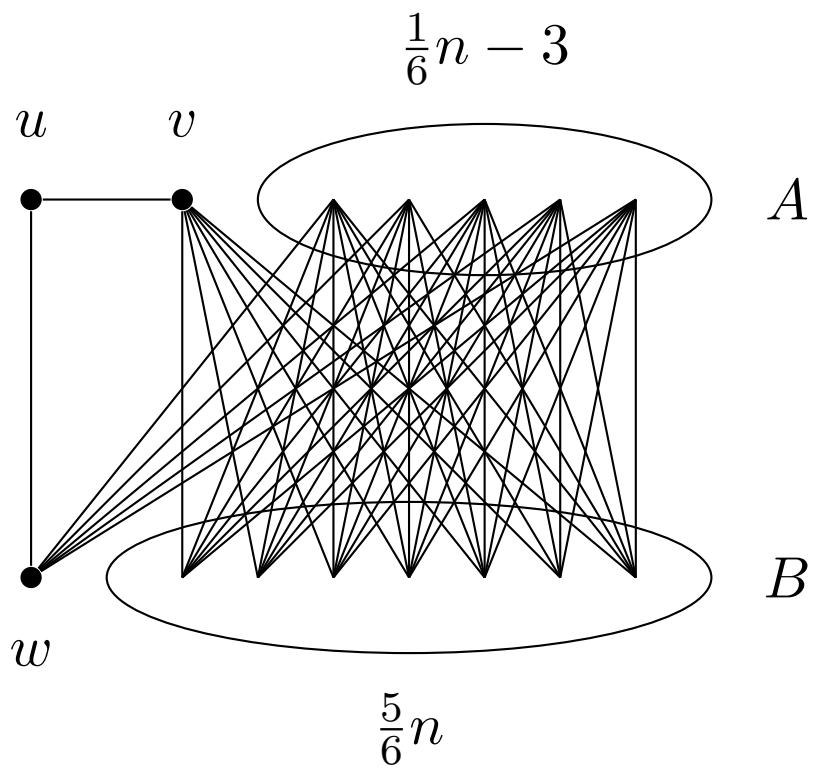

As shown in ~\cref{fig:Non-bipartite extremal graph}, this extremal graph for the balanced $5$-partition problem contains a complete bipartite subgraph with two parts $(A,B)$ of size $\frac{1}{6}n-3$ and $\frac{5}{6}n$ respectively, and the adjacency relations among the remaining three vertices, $u$, $v$, and $w$, are as shown in the figure. It is not difficult to verify that for any balanced $5$-partition $V(G-u)=V_1\cup \dots\cup V_5$ of $G-u$, $\max\{e(V_1),\dots,e(V_5)\}\geq \frac{n^2}{180}$.

Similar constructions can be obtained for $k\geq 5$, though we know from \cref{lem-stability of infty norm} that the extremal graphs of \cref{thm-balanced partition-all k} are ``almost'' bipartite. 

At the same time, it follows from \cref{thm-lp-norm-for large p} that for sufficiently large $p$ depend on $k$, the extremal graphs of $\ell_p$-norm are all bipartite graphs.

\section{Declaration on Generative AI Use}
At the very beginning of this research, we attempted to prove \cref{conj-balanced partition conjecture in K3 free graph} for $p=+\infty$ and for as large $k$ as possible. While considering the case $k=5$, we found a connection between this problem and the local density problem. Around September 2026, we were able to prove \cref{thm-find more sparse subsets} by a simple method, as shown in this paper, which simplifies a previously tedious proof. 

On November 27, 2026, we submitted only Part (1) of \cref{thm-balanced partition-all k}---which at that time was still a conjecture---to ChatGPT, asking for a proof or a counterexample. On the first attempt, ChatGPT produced a proof of \cref{thm-balanced partition-all k} for $k\leq 6$ (which corresponds exactly to the case $\alpha=\frac{1}{k}$ in \cref{thm-find more sparse subsets}). Its idea is similar to ours; the proof differs from ours but also relies on the local density result (\cref{thm-0.579}). We then imposed further restrictions, such as forbidding the use of the local density result and asking ChatGPT to eliminate the error term, and thereby obtained the full statement of Part (1) of \cref{thm-balanced partition-all k}. We obtained \cref{thm-lp-norm-for large p} by asking ChatGPT once more. Part (2) of \cref{thm-balanced partition-all k} was obtained by reading the proof of Part (1).

All AI-generated proofs were carefully checked by the authors. The authors take full responsibility for the correctness and final content of the manuscript.

\section*{Acknowledgement}
Jiaao Li and Xinyuan Li are partially supported by National Key Research and Development Program of China (No. 2022YFA1006400), National Natural Science Foundation of China (Nos. 12571371, 12222108), Natural Science Foundation of Tianjin (No. 24JCJQJC00130), and the Fundamental Research Funds for the Central Universities, Nankai University. Yan Wang is supported by National Key R\&D Program of China (No. 2022YFA1006400) and National Natural Science Foundation of China (No. 12571376). 
Zhouningxin Wang is supported by National Natural Science Foundation of China (No. 12301444) and the Fundamental Research Funds for the Central Universities, Nankai University.


{\small
\begin{thebibliography}{99}
\setlength{\itemsep}{0mm}



\bibitem{2024-balogh}
J. Balogh, F.~C. Clemen, B. Lidick\'y, 10 problems for partitions of triangle-free graphs, \emph{European J. Combin.} 121 (2024) No.103841.


\bibitem{2019-reiher}
W. Bedenknecht, G. O. Mota, C. Reiher, M. Schacht, On the local density problem for graphs of given odd-girth, \emph{J. Graph Theory} 90 (2) (2019) 137-149; 

\bibitem{2026-bispo}
C. Bispo, W. Mendonça, G. O. Mota
Sparse halves above one third,
\emph{arxiv: 2612.17292}, 2026.


\bibitem{1998-brandt}
S. Brandt, The local density of triangle-free graphs, \emph{Discrete Math.} 183 (1-3) (1998) 17-25.

\bibitem{1990-chung}
F. Chung, R.~L. Graham, On graphs not containing prescribed induced subgraphs, in: A tribute to Paul Erd\H os, Cambridge, pp 111-120.



\bibitem{1975-erdos}
P. Erd\H os, Problems and results in graph theory and combinatorial analysis, in: Proceedings of the Fifth British Combinatorial Conference, Univ. Aberdeen, Aberdeen, 1975, pp. 169-192.

\bibitem{1997-erdos}
P. Erd\H os, Some old and new problems in various branches of combinatorics, Discrete Math. 165/166 (1997) 227-231.



\bibitem{1994-erdos}
P. Erd\H os, R. J. Faudree, C. C. Rousseau, R. H. Schelp, A local density condition for triangles, \emph{Discrete Math.} 127 (1-3) (1994) 153-161.



\bibitem{1935-hall}
P.~Hall,
On representatives of subsets,
\emph{Journal of the London Mathematical Society}
10 (1935), 26-30.


\bibitem{2003-sudakov}
P. Keevash, B. Sudakov, Local density in graphs with forbidden subgraphs, \emph{Combin. Probab. Comput.} 12 (2) (2003) 139-153.

\bibitem{2006-sudakov}
P. Keevash, B. Sudakov, Sparse halves in triangle-free graphs, \emph{J. Combin. Theory Ser. B} 96 (4) (2006) 614-620.


\bibitem{1995-krivelevich}
M. Krivelevich, On the edge distribution in triangle-free graphs, \emph{J. Combin. Theory Ser. B} 63 (2) (1995) 245-260.



\bibitem{2022-ma}
X. Liu, J. Ma, Sparse halves in $K_4$-free graphs, \emph{J. Graph Theory} 99 (1) (2022) 5-25.


\bibitem{2015-norin}
S. Norin, L. Yepremyan, Sparse halves in dense triangle-free graphs, \emph{J. Combin. Theory Ser. B} 115 (2015) 1-25.


\bibitem{2021-razborov}
A.~A. Razborov, More about sparse halves in triangle-free graphs, \emph{Sb. Math.} 213 (2021) 109–128.

\bibitem{2023-reiher}
C. Reiher, $K_4$-free graphs have sparse halves, \emph{Bull. Lond. Math. Soc.} 55 (3) (2023) 1178-1195.





\end{thebibliography}
}
\end{document}